\documentclass[11pt,letterpaper]{amsart}
\usepackage[T1]{fontenc}
\usepackage[utf8]{inputenc}
\usepackage{lmodern}
\usepackage{amsmath,amssymb,amsthm}
\usepackage{tikz}
\usetikzlibrary{calc}
\definecolor{sphereblue}{RGB}{156,195,223}
\definecolor{spherecoral}{RGB}{233,148,132}
\definecolor{sphereink}{RGB}{20,62,105}
\usepackage[margin=1in]{geometry}
\usepackage[hidelinks]{hyperref}
\hypersetup{
 pdftitle={Second Moment Minimisation in Finite Sphere Packings},
 pdfauthor={Jose Ayala Hoffmann and Fabian Henry Vilaxa},
 pdfsubject={Second moment of hard ball packings},
 pdfkeywords={sphere packing, second moment, rolling space, realised contacts}
}
\numberwithin{equation}{section}
\newtheorem{theorem}{Theorem}[section]
\newtheorem{proposition}[theorem]{Proposition}
\newtheorem{lemma}[theorem]{Lemma}
\newtheorem{corollary}[theorem]{Corollary}
\theoremstyle{definition}

\theoremstyle{remark}
\newtheorem{remark}[theorem]{Remark}

\DeclareMathOperator{\Hess}{Hess}
\DeclareMathOperator{\SO}{SO}
\DeclareMathOperator{\SE}{SE}
\newcommand{\R}{\mathbb R}
\newcommand{\Sn}{\mathcal S_n}
\newcommand{\bc}{\mathbf c}
\newcommand{\bv}{\mathbf v}
\newcommand{\bw}{\mathbf w}
\newcommand{\bx}{\mathbf x}
\newcommand{\bs}{\mathbf s}
\newcommand{\bu}{\mathbf u}
\newcommand{\blambda}{\boldsymbol\lambda}
\newcommand{\cbar}{\overline{\mathbf c}}
\newcommand{\vbar}{\overline{\mathbf v}}
\newcommand{\wbar}{\overline{\mathbf w}}
\newcommand{\Roll}{\mathrm{\mathbf{Roll}}}
\newcommand{\Adm}{\mathrm{\mathbf{Adm}}}

\title{Second Moment Minimisation in Finite Sphere Packings}
\author{Jos\'e Ayala Hoffmann}
\address{Universidad de Tarapac\'a, Iquique, Chile}
\email{jayalhoff@gmail.com}
\author{Fabi\'an Henry Vilaxa}
\address{Universidad de Tarapac\'a, Iquique, Chile}
\email{fabian.henry.vilaxa@alumnos.uta.cl}
\date{}

\begin{document}
\begin{abstract}
How tightly can a finite collection of congruent hard spheres be packed around
its centroid?  We prove that, in arbitrary dimension, the unrestricted second moment
minimisation problem reduces to a finite set of candidate moment values
determined by realised contact graphs.
We establish local optimality criteria
based on centroidal contact balance, rolling spaces and intrinsic
second variation. Combining these criteria with geometric arguments
and verified computations, we prove that the triangular bipyramid is
the unique minimum second moment packing of five congruent
spheres in \(\R^3\) up to isometry and relabelling. 
\end{abstract}

\maketitle
\setlength{\abovedisplayskip}{11pt plus 3pt minus 2pt}
\setlength{\belowdisplayskip}{11pt plus 3pt minus 2pt}
\setlength{\abovedisplayshortskip}{8pt plus 3pt minus 2pt}
\setlength{\belowdisplayshortskip}{8pt plus 3pt minus 2pt}
\setlength{\jot}{4pt}


\section{Prelude}
\label{sec:introduction}

The second moment problem asks how tightly a finite collection
of congruent hard spheres can be packed about their centroid.
For centres \(\bc=(\bc_1,\ldots,\bc_n)\in(\R^d)^n\)
with pairwise distances at least two and centroid
\(\cbar=\frac1n\sum_i\bc_i\), we seek to minimise
\[
 M(\bc)=\frac12\sum_{i=1}^n\|\bc_i-\cbar\|^2
       =\frac1{2n}\sum_{i<j}\|\bc_i-\bc_j\|^2
\]
over all packings of \(n\) unit balls in \(\R^d\).


Sloane, Hardin, Duff and Conway~\cite{sloane} studied
the second moment problem for packings of up to \(32\)
unit spheres in \(\R^3\), obtaining putatively optimal
configurations through numerical optimisation. Their
proofs of optimality extend to four spheres, and their
second moment omits the factor \(1/2\), so their value
\(28/3\) for five spheres is \(14/3\) in our normalisation.
Later enumerations of small sphere packings impose rigidity
conditions. Arkus, Manoharan and Brenner~\cite{arkus} derived
all packings of at most ten spheres with at least three
contacts per sphere and at least \(3n-6\) contacts.
A minimiser of the second moment is not known a priori
to satisfy these conditions. We establish the first case beyond the range of~\cite{sloane},
determining the minimum second moment for five spheres and proving
the uniqueness of the minimiser up to isometry and relabelling. The problem also arises in experiments involving colloidal
microspheres confined to shrinking emulsion droplets,
where the second moment of the mass distribution governs
cluster formation~\cite{mep}.

Our first result, Theorem~\ref{thm:finite-reduction},
reduces this minimisation problem, for arbitrary \(n\)
and \(d\), to finitely many moment values determined
by realised contact graphs and their centroidal contact
balances. The reduction requires no rigidity assumption
or prescribed contact pattern.

This finite reduction follows from a local calculus of
realised contact geometry where the geometry of the contacts
determines the admissible cone \(\Adm(\bc)\), which we
prove coincides with the tangent cone to the feasible
configuration space.
This characterisation of admissible variations yields
a centroidal contact balance with nonnegative multipliers
at every local minimiser.

For each exact contact graph, the packings satisfying
the centroidal contact balance form a semialgebraic set.
We prove that the second moment is constant on each of
its connected components. Since semialgebraic sets have
finitely many connected components and there are finitely
many contact graphs, the minimum is the least of finitely
many exactly determinable real algebraic values, even
when the balanced realisations form continuous families.

To analyse the local minimality of these realisations,
we complement the finite reduction with a geometric
theory based on rolling spaces. The rolling space
\(\Roll(\bc)\) consists of the variations that preserve
all realised contact distances to first order and
coincides with the space of infinitesimal flexes of
the realised contact framework.
Using rolling spaces, local Euclidean slices and the
intrinsic Hessian, we establish local optimality criteria
and a contact leaf obstruction. These results extend
the methods developed for planar packings in~\cite{planar}
and provide geometric means of excluding candidate
realisations and establishing local minimality.

\begin{figure}[htbp]
\centering
\begin{tikzpicture}[x=1.28cm,y=1.28cm]
\coordinate (s1) at (0.99338,-0.19994);
\coordinate (s2) at (0.01311,0.39216);
\coordinate (s3) at (-1.00649,-0.19222);
\coordinate (s4) at (0.00000,1.53592);
\coordinate (s5) at (0.00000,-1.53592);
\shade[ball color=sphereblue,opacity=0.45] (s2) circle[radius=1];
\draw[sphereink!65,opacity=0.64,line width=0.5pt] (s2) circle[radius=1];
\shade[ball color=spherecoral,opacity=0.45] (s5) circle[radius=1];
\draw[sphereink!65,opacity=0.64,line width=0.5pt] (s5) circle[radius=1];
\shade[ball color=sphereblue,opacity=0.45] (s3) circle[radius=1];
\draw[sphereink!65,opacity=0.64,line width=0.5pt] (s3) circle[radius=1];
\shade[ball color=sphereblue,opacity=0.45] (s1) circle[radius=1];
\draw[sphereink!65,opacity=0.64,line width=0.5pt] (s1) circle[radius=1];
\shade[ball color=spherecoral,opacity=0.45] (s4) circle[radius=1];
\draw[sphereink!65,opacity=0.64,line width=0.5pt] (s4) circle[radius=1];
\draw[black!68,opacity=0.82,line width=0.72pt,line cap=round] (s1)--(s2);
\draw[black!68,opacity=0.82,line width=0.72pt,line cap=round] (s1)--(s3);
\draw[black!68,opacity=0.82,line width=0.72pt,line cap=round] (s2)--(s3);
\draw[black!68,opacity=0.82,line width=0.72pt,line cap=round] (s1)--(s4);
\draw[black!68,opacity=0.82,line width=0.72pt,line cap=round] (s2)--(s4);
\draw[black!68,opacity=0.82,line width=0.72pt,line cap=round] (s3)--(s4);
\draw[black!68,opacity=0.82,line width=0.72pt,line cap=round] (s1)--(s5);
\draw[black!68,opacity=0.82,line width=0.72pt,line cap=round] (s2)--(s5);
\draw[black!68,opacity=0.82,line width=0.72pt,line cap=round] (s3)--(s5);
\fill[black!68] (s1) circle[radius=0.035];
\node[font=\footnotesize,text=black!78,inner sep=0.3pt] at ($(s1)+(0.22000,0.07000)$) {1};
\fill[black!68] (s2) circle[radius=0.035];
\node[font=\footnotesize,text=black!78,inner sep=0.3pt] at ($(s2)+(0.25000,0.00000)$) {2};
\fill[black!68] (s3) circle[radius=0.035];
\node[font=\footnotesize,text=black!78,inner sep=0.3pt] at ($(s3)+(-0.22000,0.07000)$) {3};
\fill[black!68] (s4) circle[radius=0.035];
\node[font=\footnotesize,text=black!78,inner sep=0.3pt] at ($(s4)+(0.00000,0.29000)$) {4};
\fill[black!68] (s5) circle[radius=0.035];
\node[font=\footnotesize,text=black!78,inner sep=0.3pt] at ($(s5)+(0.00000,-0.29000)$) {5};
\end{tikzpicture}
\caption{The triangular bipyramid, the unique minimum
second moment packing of five unit spheres, with \(M=14/3\).
The equatorial centres are labelled \(1,2,3\), and the
poles are \(4,5\). Grey segments represent the nine
realised contacts. The pole pair \(45\) is the sole
noncontact.}
\label{fig:bipyramid-contact}
\end{figure}
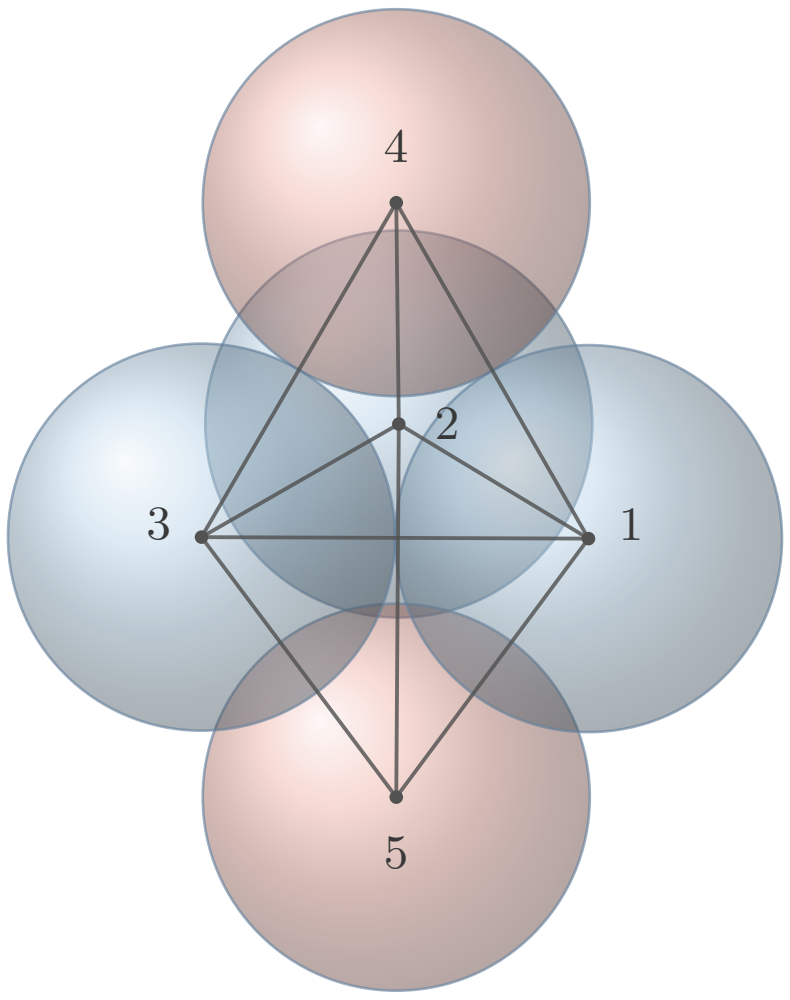

In Theorem~\ref{thm:five-sphere-global}, we prove that
the minimum second moment of five unit spheres in
\(\R^3\) is \(14/3\), attained uniquely, up to isometry
and relabelling, by the triangular bipyramid, thereby
confirming the optimality of the configuration proposed
in~\cite{sloane}, see Figure \ref{fig:bipyramid-contact}. The proof which is computer assisted combines geometric arguments, a contact graph
census, a verified planar interval search and a spatial
algebraic search. The accompanying verification code and computational report (SSMP) are available from the authors upon request~\cite{ssmp}.

Section~\ref{sec:configuration-space} establishes the
finite reduction in arbitrary dimension.
Section~\ref{sec:five-sphere-setup} formulates the
five-sphere problem and establishes an explicit upper bound.
Section~\ref{sec:connected} proves that global minimisers
for five spheres have connected contact graphs.
Section~\ref{sec:rolling} studies admissible and rolling
spaces, while Section~\ref{sec:slice} develops local
Euclidean slices.
Section~\ref{sec:first-second} develops the intrinsic
second order theory on realised contact manifolds.
Section~\ref{sec:criteria} establishes the contact leaf
obstruction and local optimality criteria.
Finally, Section~\ref{sec:computation} combines the contact
graph census, the geometric classification of critical
realisations and verified computations to establish the
five sphere theorem.

\section{Finite reduction in arbitrary dimension}
\label{sec:configuration-space}

\subsection{Feasible configurations and compact normalisation}

Let \(n,d\geq1\). A configuration is an ordered tuple of centres of unit balls,
\[
 \bc=(\bc_1,\ldots,\bc_n)\in(\R^d)^n.
\]
We use unit radii throughout. The feasible configuration space is
\begin{equation}
\label{eq:Sn}
 \mathcal S_{n,d}=\{\bc\in(\R^d)^n:\|\bc_i-\bc_j\|\geq2
                 \text{ for all }i\ne j\}.
\end{equation}
The centroid is
\[
 \cbar=\frac1n\sum_{i=1}^n\bc_i.
\]
We define the centroidal second moment on the whole ambient space by
\begin{equation}
\label{eq:objective}
 M(\bc)=\frac12\sum_{i=1}^n\|\bc_i-\cbar\|^2.
\end{equation}
Expanding the squared norms also gives the pairwise identity
\begin{equation}
\label{eq:pairwise-objective}
 M(\bc)=\frac1{2n}\sum_{i<j}\|\bc_i-\bc_j\|^2.
\end{equation}
This identity expresses the same objective using only pairwise distances.
The second moment is invariant under every Euclidean isometry and under permutations of
the labels.

Let
\[
 Z_n=\left\{\bc\in(\R^d)^n:\sum_{i=1}^n\bc_i=0\right\}.
\]
Subtracting the centroid
preserves all pairwise distances and gives the unique representative of each
translation orbit in \(Z_n\). This linear subspace has dimension \(d(n-1)\).
On this subspace,
\[
 M(\bc)=\frac12\sum_{i=1}^n\|\bc_i\|^2.
\]
For \(U>0\), set
\begin{equation}
\label{eq:compact-sublevel}
 \mathcal S_{n,d}(U)=\{\bc\in\mathcal S_{n,d}\cap Z_n:M(\bc)\leq U\}.
\end{equation}

\begin{lemma}
\label{lem:existence}
The set \(\mathcal S_{n,d}(U)\) is compact, and \(M\) attains its minimum on
\(\mathcal S_{n,d}\) for every \(n\geq1\).
\end{lemma}
\begin{proof}
The sublevel is closed. Each of its centres satisfies
\[
 \|\bc_i\|^2\leq\sum_{k=1}^n\|\bc_k\|^2=2M(\bc)\leq2U,
\]
so the sublevel is bounded and therefore compact. Choose any feasible
configuration and let \(U>0\) be at least its second moment. Every
configuration with second moment at most \(U\) can be centred without
changing its second moment. Continuity on the resulting nonempty
compact sublevel gives a global minimiser.
\end{proof}

\subsection{Exact contacts and realisation sets}

For \(i<j\), define the contact function
\begin{equation}
\label{eq:gij}
 g_{ij}(\bc)=\frac12\|\bc_i-\bc_j\|^2-2,
 \qquad g_{ji}=g_{ij}.
\end{equation}
Thus feasibility means \(g_{ij}\geq0\), and contact means \(g_{ij}=0\).
The realised contact graph is defined by
\[
 \begin{aligned}
 G(\bc)&=(V,E(\bc)),\qquad V=\{1,\ldots,n\},\\
 E(\bc)&=\{\{i,j\}:g_{ij}(\bc)=0\}.
 \end{aligned}
\]
We write \(ij\) for an unordered
edge when the meaning is clear.

For a simple graph \(G=(V,E)\) on the vertex set \(V=\{1,\ldots,n\}\),
its exact realisation set and active contact map
\(F_G:(\R^d)^n\longrightarrow\R^{|E|}\) are
\begin{equation}
\label{eq:exact-realisation}
 \begin{split}
 \mathcal C(G)&=\{\bc\in\mathcal S_{n,d}:g_{ij}(\bc)=0\text{ for }ij\in E,
                         \quad g_{ij}(\bc)>0\text{ for }ij\notin E\},\\
 F_G(\bc)&=(g_{ij}(\bc))_{ij\in E}.
 \end{split}
\end{equation}
The strict inequalities prevent an additional contact from being assigned
to the wrong graph. A graph is realisable precisely when \(\mathcal C(G)\)
is nonempty. Its realisation set need not be a smooth manifold or consist
of finitely many configurations modulo isometry.

\subsection{Admissible directions and centroidal contact balance}

At a contact \(ij\), put \(\bu_{ij}=(\bc_j-\bc_i)/2\). The differential is
\[
 \begin{aligned}
 Dg_{ij}(\bc)[\bv]
 &=\langle\bc_i-\bc_j,\bv_i-\bv_j\rangle\\
 &=2\langle\bu_{ij},\bv_j-\bv_i\rangle.
 \end{aligned}
\]
Contacts may open but cannot shorten to first order. The admissible
first order velocities form the cone
\begin{equation}
\label{eq:admissible-cone}
 \Adm(\bc)=\{\bv\in(\R^d)^n:Dg_{ij}(\bc)[\bv]\geq0
                                      \text{ for }ij\in E(\bc)\}.
\end{equation}

The tangent cone of the feasible space satisfies
\begin{equation}
\label{eq:exact-tangent-cone}
 T_{\mathcal S_{n,d}}(\bc)=\Adm(\bc).
\end{equation}
Every limiting feasible direction has nonnegative derivatives at the
active contacts. At each active contact \(ij\), the exact expansion is
\begin{equation}
\label{eq:contact-expansion}
 g_{ij}(\bc+t\bv)
 =tDg_{ij}(\bc)[\bv]+\frac{t^2}{2}\|\bv_i-\bv_j\|^2.
\end{equation}
If \(\bc+t_m\bw^{(m)}\) is feasible with \(t_m\downarrow0\) and
\(\bw^{(m)}\to\bw\), this expansion gives
$$Dg_{ij}(\bc)[\bw^{(m)}]\geq-\tfrac{t_m}{2}\|\bw_i^{(m)}-\bw_j^{(m)}\|^2$$
hence \(Dg_{ij}(\bc)[\bw]\geq0\).
Conversely, if \(\bv\in\Adm(\bc)\), the right-hand side of
\eqref{eq:contact-expansion} is nonnegative for \(t\geq0\).
The finitely many noncontact inequalities remain strict for
sufficiently small \(t\geq0\). Hence \(\bc+t\bv\) is feasible for
all sufficiently small \(t\geq0\).
We call \(\bc\) an \emph{ambient local minimiser} if
\(M(\bx)\geq M(\bc)\) for all sufficiently nearby
\(\bx\in\mathcal S_{n,d}\).

Differentiating the globally defined functional gives
\begin{equation}
\label{eq:variations}
 \begin{split}
 DM(\bc)[\bv]&=\sum_i\langle\bc_i-\cbar,\bv_i\rangle,\\
 \nabla_{\bc_i}M&=\bc_i-\cbar,\\
 D^2M(\bc)[\bv,\bw]&=\sum_i
                  \langle\bv_i-\vbar,\bw_i-\wbar\rangle.
 \end{split}
\end{equation}
Here \(\vbar\) and \(\wbar\) are the mean velocity vectors.
These formulas hold on all of \((\R^d)^n\). In particular, the ambient
Hessian is positive semidefinite and has only translations in its kernel.
The second order restrictions below concern the objective on a contact
manifold, whose curvature also contributes to the second variation.

\begin{proposition}
\label{prop:first-order}
At an ambient local minimiser \(\bc\), let \(G=(V,E)=G(\bc)\).
There exist multipliers
\(\lambda_{ij}\geq0\), one for each contact, such that
\begin{equation}
\label{eq:balance}
 \begin{aligned}
 \nabla M(\bc)&=DF_G(\bc)^T\blambda,\\
 \bc_i-\cbar&=\sum_{j:ij\in E}\lambda_{ij}(\bc_i-\bc_j).
 \end{aligned}
\end{equation}
\end{proposition}
\begin{proof}
Let \(\bv\in\Adm(\bc)\). By~\eqref{eq:contact-expansion} and the
strict inequalities at noncontacts, \(\bc+t\bv\) is feasible for all
sufficiently small \(t\geq0\). Local minimality therefore gives
\[
 \bv\in\Adm(\bc)\quad\Longrightarrow\quad
 \langle\nabla M(\bc),\bv\rangle\geq0.
\]
Farkas' lemma now yields
\[
 \nabla M(\bc)=DF_G(\bc)^T\blambda,\qquad \blambda\geq0.
\]
Its vertex equations give the second equality
in~\eqref{eq:balance}.
\end{proof}

We call~\eqref{eq:balance} the \emph{centroidal contact balance}.
For a fixed graph \(G\), a configuration satisfying the contact equations
\(F_G(\bc)=0\) and the balance~\eqref{eq:balance} with real multipliers,
without a sign restriction, is called a \emph{critical realisation}.
It is an \emph{admissible critical realisation} if \(\bc\in\mathcal C(G)\).
Pairing the vertex equations of the balance with \(\bc_i-\cbar\) and summing gives
\begin{equation}
\label{eq:moment-balance}
 M(\bc)=2\sum_{ij\in E}\lambda_{ij},
\end{equation}
because each contact has squared length four. Nonnegative balance is a
necessary condition. Strict positivity is not required here, and if the
multipliers are unique, a negative entry excludes the candidate. When they
are nonunique, the question is whether a nonnegative choice exists. A
particular signed solution does not decide that question.

\subsection{Stationary values and the unrestricted minimum}

Let \(K_n\) denote the complete graph on \(\{1,\ldots,n\}\).
Throughout, \(G\subseteq K_n\) denotes a graph on the same vertex set.
For each \(G\subseteq K_n\), let \(\mathcal B(G)\) be
the set of configurations in \(\mathcal C(G)\cap Z_n\) admitting
the balance~\eqref{eq:balance} with nonnegative multipliers.

\begin{theorem}[Finite reduction in arbitrary dimension]
\label{thm:finite-reduction}
For every \(n,d\geq1\), the set
\[
 \mathcal V_{n,d}=\bigcup_{G\subseteq K_n}M(\mathcal B(G))
\]
is finite and nonempty, and
\[
 \min_{\bc\in\mathcal S_{n,d}}M(\bc)=\min\mathcal V_{n,d}.
\]
A centred feasible configuration is a global minimiser if and only if
it belongs to one of the sets \(\mathcal B(G)\) and has moment
\(\min\mathcal V_{n,d}\).
\end{theorem}
\begin{proof}
For fixed \(G\), the centred exact realisation constraints and
the balance equations with \(\lambda_{ij}\geq0\) are polynomial
equalities and inequalities in the centres and the multipliers.
Projection onto the centre coordinates shows by Tarski--Seidenberg
that \(\mathcal B(G)\) is semialgebraic. It is therefore a finite disjoint
union of connected Nash submanifolds of
\((\R^d)^n\)~\cite[Proposition~2.9.10]{bcr}. In particular, it has finitely
many connected components, and each component is a finite union of these
submanifolds.

Let \(N\) be one of these submanifolds and let \(\bc(t)\) be a \(C^1\)
curve in \(N\). At each \(t\) choose any nonnegative balance multipliers
at \(\bc(t)\). Then
\[
 \frac{d}{dt}M(\bc(t))
 =\sum_{ij\in E(G)}\lambda_{ij}Dg_{ij}(\bc(t))[\dot{\bc}(t)]
 =0,
\]
since each contact function in the sum vanishes along the curve. Thus
\(M\) is constant on each such submanifold, and it takes finitely many
values on each connected component of \(\mathcal B(G)\). Being continuous,
it is constant on each connected component. There are finitely
many labelled graphs, so \(\mathcal V_{n,d}\) is finite.

By Lemma~\ref{lem:existence}, a centred global minimiser exists,
and Proposition~\ref{prop:first-order} puts it in \(\mathcal B(G)\)
for its exact contact graph. Every point of every \(\mathcal B(G)\)
is feasible. This proves the minimum formula and the assertion
about equality.
\end{proof}

\begin{remark}
The finiteness of the critical values can also be obtained
from the nonsmooth Morse--Sard theorem in~\cite{bdls}.
Our proof gives an explicit reduction in terms of exact
contact graphs and centroidal contact balances.
\end{remark}

\begin{corollary}
\label{cor:effective-determination}
For fixed integers \(n,d\geq1\), the elements of \(\mathcal V_{n,d}\) are
real algebraic numbers and can be determined exactly, as can their minimum.
\end{corollary}
\begin{proof}
For fixed \(n,d\) and unit radius, real quantifier elimination applied
to the polynomial conditions defining \(\mathcal B(G)\), together with
\(t=M(\bc)\), gives a description of the possible values of \(t\) by
rational polynomial sign conditions~\cite[Chapter~14]{basupollackroy}.
Taking the disjunction over the finitely many contact graphs gives
\(\mathcal V_{n,d}\). Since this set is finite, its elements are among
the real roots of the nonzero polynomials in that description. Exact
root isolation and sign testing therefore determine
\(\mathcal V_{n,d}\) and its minimum.
\end{proof}


A connected component of \(\mathcal B(G)\) may have positive dimension
and still contribute a single moment value. For example, the centred
critical family of Proposition~\ref{prop:family} admits a nonnegative
balance with four unit multipliers and two zero multipliers.
By~\eqref{eq:moment-balance}, it contributes the value
\(8\in\mathcal V_{5,3}\).

\section{The problem for five spheres}
\label{sec:five-sphere-setup}

For the spatial application we write \(\Sn=\mathcal S_{n,3}\).
The affine rank of a configuration is the dimension of the affine hull
of its centres.
An elementary construction provides the upper bound used to restrict
the global search to a compact sublevel.

\begin{lemma}
\label{lem:upper-bounds}
The minimum of \(M\) is at most \(14/3\) for five spheres. No collinear
configuration is a global minimiser.
\end{lemma}
\begin{proof}
For five spheres, take the centres
\[
 \left(\frac2{\sqrt3},0,0\right),\quad
 \left(-\frac1{\sqrt3},\pm1,0\right),\quad
 \left(0,0,\pm\sqrt{\frac83}\right).
\]
The signs denote two centres in each pair. The three equatorial distances
and all six distances from equatorial centres to poles equal two. The distance between the poles
is greater than two. The centroid is zero, and the sum of squared norms is
\(28/3\), giving \(M=14/3\).

If the centres are collinear, order them along their line. Separation gives
\(\|\bc_j-\bc_i\|\geq2(j-i)\) for \(i<j\). Using~\eqref{eq:pairwise-objective},
\[
 M(\bc)\geq\frac2n\sum_{i<j}(j-i)^2
          =\frac{n(n^2-1)}6.
\]
For five centres this is 20, strictly above the constructed upper bound.
\end{proof}

The following sections develop the spatial calculus used in the
contact graph proof of Section~\ref{sec:computation}.

\section{Excluding disconnected minimisers}
\label{sec:connected}

The bipyramid gives a feasible value of \(14/3\). At or below this value,
the condition on component centroids rules out disconnected local minima.

\begin{lemma}
\label{lem:component-centroids}
At an ambient local minimiser, the centroid of each connected contact
component equals the centroid of the whole configuration.
\end{lemma}
\begin{proof}
Translate one component by a small vector, keeping the other centres fixed.
All intercomponent separations are strict, so both signs of the translation
are feasible. The first variation is therefore zero for every translation
vector, giving
\[
 \sum_{i\in C}(\bc_i-\cbar)=0
\]
for each component \(C\).
\end{proof}

\begin{proposition}
\label{prop:connected}
No disconnected packing of five spheres with \(M\leq14/3\) is an ambient
local minimiser. Consequently, every global minimiser has a connected
contact graph.
\end{proposition}
\begin{proof}
Suppose \(\bc\) is such a local minimiser and translate its centroid to
zero. By Lemma~\ref{lem:component-centroids}, every component has
centroid zero. If a component is a singleton, its centre is zero and
every other centre is strictly farther than two from it. Thus
\(M>\tfrac12\cdot4\cdot4=8>14/3\), a contradiction.

Without a singleton, the two components have orders two and three.
The component with two centres is \(\{u,-u\}\), with \(\|u\|=1\). Write the
other component as \(\{x_1,x_2,x_3\}\), where \(\sum_r x_r=0\).
It contains a contact path of two edges, so its three pairwise squared
distances are at most \(4,4,16\), respectively. The pairwise identity
then gives
\[
 \sum_{r=1}^3\|x_r\|^2
 =\frac13\sum_{r<s}\|x_r-x_s\|^2\leq8.
\]
All six intercomponent distances are strictly greater than two, so
their squared distances sum to more than \(24\). Yet
\[
 \sum_{r=1}^3\bigl(\|x_r-u\|^2+\|x_r+u\|^2\bigr)
 =2\sum_{r=1}^3\|x_r\|^2+6\leq22,
\]
another contradiction. The bipyramid of Lemma~\ref{lem:upper-bounds}
has value \(14/3\), so any global minimiser meets the stated sublevel
and must be connected.
\end{proof}

\section{Admissible and rolling spaces}
\label{sec:rolling}

From here on, we work in \(\R^3\).

A smooth local piece of the exact realisation set is called a
\emph{realised contact manifold}. We use this term only when the local
manifold property is justified.

\begin{lemma}
\label{lem:constant-rank}
If \(F_G\) has constant rank in an ambient neighbourhood of
\(\bc\in\mathcal C(G)\), then \(\mathcal C(G)\) is a smooth manifold near
\(\bc\), with tangent space \(\ker DF_G(\bc)\). In particular, this holds
when \(DF_G(\bc)\) has full row rank.
\end{lemma}
\begin{proof}
The constant rank theorem gives the local manifold \(F_G^{-1}(0)\) and its
tangent space~\cite{lee}. All nonedges have strictly positive slack at
\(\bc\). After shrinking the neighbourhood their inequalities remain strict.
The zero set therefore agrees locally with \(\mathcal C(G)\). Full row
rank at the point persists in a neighbourhood and is the maximal possible
rank of the map.
\end{proof}

The velocities preserving every contact to first order form the
\emph{rolling space},
\begin{equation}
\label{eq:rolling-space}
 \Roll(\bc)=\{\bv\in(\R^3)^n:Dg_{ij}(\bc)[\bv]=0
                                      \text{ for }ij\in E(\bc)\}.
\end{equation}
Equivalently, it is the kernel of the active contact matrix:
\[
 \Roll(\bc)=\ker DF_{G(\bc)}(\bc).
\]
Thus \(\Roll(\bc)=\Adm(\bc)\cap(-\Adm(\bc))\).
Under Lemma~\ref{lem:constant-rank}, the rolling space is the
tangent space of the realised contact manifold. At singular configurations,
a vector in this kernel need not be the velocity of a curve preserving all
contacts.

Spatial rigid velocities have the form
\begin{equation}
\label{eq:rigid-space}
 R(\bc)=\{(a+\omega\times\bc_i)_{i=1}^n:a,\omega\in\R^3\}.
\end{equation}
They lie in \(\Roll(\bc)\), since a cross product with a contact vector
is perpendicular to it. A configuration is \emph{rolling rigid} when
\(\Roll(\bc)=R(\bc)\).

If the centres are noncollinear, \(R(\bc)\) has dimension six. Indeed,
\(a+\omega\times\bc_i=0\) for every \(i\) forces \(\omega\) to be
parallel to all centre differences, hence to vanish. Then \(a=0\).
For collinear configurations with at least two centres, the dimension is
five because rotation about the centre line acts trivially. A noncollinear
planar configuration still has a spatial rigid motion orbit of dimension six.

We call \(\bc\) an \emph{ambient strict local minimiser modulo rigid motions} if
\(M(\bx)>M(\bc)\) for all sufficiently nearby \(\bx\in\Sn\) outside the
orbit of \(\bc\) under \(\SE(3)\). Here \(\SE(3)\) is the group of
orientation preserving Euclidean motions, with rotation subgroup
\(\SO(3)\). Global equivalence also allows reflections and relabelling.

\section{Local Euclidean slices}
\label{sec:slice}

Rigid motions change the position and orientation of a configuration
without changing its shape or second moment. Near a noncollinear
configuration, an affine section transverse to these motions gives local
coordinates for shape changes. The centres may lie in a plane; they need
not span all of \(\R^3\).
The slice has dimension \(3n-6\), which is nine for five centres.
Lemma~\ref{lem:upper-bounds} excludes collinear configurations from
the sublevel relevant to the minimum for five spheres.

\begin{lemma}
\label{lem:local-slice}
Let \(\bc\in\Sn\) be noncollinear. With the standard inner product on
\((\R^3)^n\), put
\[
 \Sigma_{\bc}=\bc+R(\bc)^\perp.
\]
Every \(\bx\) sufficiently close to \(\bc\) has a unique representation
\[
 \bx_i=a+Q_\omega\bs_i,\qquad \bs\in\Sigma_{\bc},
\]
with \((\bs,a,\omega)\) close to \((\bc,0,0)\), where
\(Q_\omega=\exp(\Omega_\omega)\in\SO(3)\) and
\(\Omega_\omega x=\omega\times x\).
\end{lemma}
\begin{proof}
Consider the smooth map
\(\Phi(\bs,a,\omega)=(a+Q_\omega\bs_i)_{i=1}^n\).
Its derivative at \((\bc,0,0)\) sends \((z,b,\eta)\) to
\[
 z+(b+\eta\times\bc_i)_{i=1}^n.
\]
The first term lies in \(R(\bc)^\perp\). Noncollinearity makes
\((b,\eta)\mapsto(b+\eta\times\bc_i)_i\) an isomorphism onto
\(R(\bc)\). Thus the derivative is an isomorphism by the orthogonal
decomposition \((\R^3)^n=R(\bc)^\perp\oplus R(\bc)\). The inverse
function theorem gives the local representation and uniqueness.
\end{proof}

\begin{lemma}
\label{lem:slice-reduction}
A noncollinear \(\bc\in\Sn\) is an ambient strict local minimiser of
\(M\) modulo orientation preserving Euclidean motions if and only if
it is a strict local minimiser of \(M\) on \(\Sn\cap\Sigma_{\bc}\).
\end{lemma}
\begin{proof}
The representation in Lemma~\ref{lem:local-slice} preserves feasibility
and \(M\), because Euclidean motions preserve pairwise distances.
For a labelled noncollinear configuration, a rigid motion taking
\(\bc\) to a sufficiently close point of its orbit is itself close to
the identity, as seen from any three noncollinear centres. Local
uniqueness therefore says that a nearby \(\bx\) belongs to the orbit
of \(\bc\) exactly when its slice representative is \(\bc\). The two strict
minimum statements are therefore equivalent.
\end{proof}

\section{Intrinsic second order}
\label{sec:first-second}

\subsection{The intrinsic Hessian on a realised contact manifold}

Let \(N\) be an actual smooth realised contact manifold through \(\bc\).
An ambient local minimiser is a critical point of \(M|_N\), since curves
in \(N\) are feasible in both parameter directions. More generally, at any
critical point of \(M|_N\), choose local coordinates
\(\phi(0)=\bc\) and define
\begin{equation}
\label{eq:intrinsic-definition}
 \Hess_N M(\bc)[D\phi(0)\xi,D\phi(0)\eta]
       =D^2(M\circ\phi)(0)[\xi,\eta].
\end{equation}
This symmetric bilinear form is independent of the coordinates: the extra
term in the change of variables formula for second derivatives contains
\(d(M|_N)(\bc)\), which vanishes.

\begin{proposition}
\label{prop:intrinsic-formula}
Suppose \(N\) is locally defined by independent smooth equations
\(h_1=\cdots=h_r=0\), and
\[
 dM(\bc)=\sum_a\mu_a\,dh_a(\bc).
\]
Then
\begin{equation}
\label{eq:intrinsic-lagrangian}
 \Hess_N M(\bc)[\bv,\bv]
 =D^2M(\bc)[\bv,\bv]-\sum_a\mu_aD^2h_a(\bc)[\bv,\bv],
 \qquad \bv\in T_{\bc}N.
\end{equation}
\end{proposition}
\begin{proof}
For a smooth curve \(\gamma\) in \(N\) with
\(\gamma(0)=\bc\) and \(\gamma'(0)=\bv\), differentiating
\(h_a\circ\gamma=0\) twice gives
\[
 dh_a(\bc)[\gamma''(0)]=-D^2h_a(\bc)[\bv,\bv].
\]
The second derivative of \(M\circ\gamma\) is
\[
 (M\circ\gamma)''(0)
 =D^2M(\bc)[\bv,\bv]+dM(\bc)[\gamma''(0)].
\]
Substituting the multiplier representation proves the formula.
\end{proof}

When an independent contact subsystem \(E_0\) locally defines \(N\), the
formula becomes
\begin{equation}
\label{eq:contact-hessian}
 \Hess_N M(\bc)[\bv,\bv]
 =\sum_i\|\bv_i-\vbar\|^2
    -\sum_{ij\in E_0}\lambda_{ij}\|\bv_i-\bv_j\|^2,
 \qquad \bv\in T_{\bc}N.
\end{equation}
Here the multipliers represent \(dM\) using that defining subsystem.
In a neighbourhood of constant rank one can choose such independent local
contact equations. A singular configuration requires a separate description
of the actual feasible contact set before the same reasoning can be used.

\begin{lemma}
\label{lem:second-order}
Let \(\bc\) be a critical point of \(M|_N\), where \(N\) is a smooth
realised contact manifold. If \(\Hess_N M(\bc)[\bv,\bv]<0\) for some
\(\bv\in T_{\bc}N\), then \(\bc\) is not an ambient local minimiser.
\end{lemma}
\begin{proof}
A local chart supplies a curve in \(N\) with initial velocity \(\bv\).
Its first derivative of \(M\) is zero and its second derivative is negative,
so nearby feasible points have smaller second moment.
\end{proof}

For eigenvalue calculations, represent the intrinsic form in an orthonormal
basis of the actual tangent space. At a noncollinear point of a locally
invariant contact manifold, its intersection with the slice of
Lemma~\ref{lem:local-slice} has tangent space
\(T_{\bc}N\cap R(\bc)^\perp\), so this smaller space may be used. At a
critical point on such an invariant manifold, rigid velocities lie in the
kernel of the intrinsic Hessian. They are not in general in the kernel of
the ambient Hessian in~\eqref{eq:variations}. Eigenvalues of an unrestricted
Lagrangian matrix therefore do not directly give a valid exclusion test.

A positive semidefinite intrinsic Hessian is only a necessary check in
general. In particular, a contact with zero multiplier may open along a
direction in \(\Adm(\bc)\setminus\Roll(\bc)\) on which the first variation
vanishes. The following section gives a separate sufficient criterion.

\section{Contact leaves and local minimum criteria}
\label{sec:criteria}

\subsection{The contact leaf obstruction}

A contact leaf is a vertex of degree one in \(G(\bc)\). Its single contact
imposes a strong restriction on its position relative to the centroid.

\begin{lemma}
\label{lem:leaf}
If \(\bc\) is an ambient local minimiser and \(i\) is a contact leaf
with neighbour \(j\), then
\begin{equation}
\label{eq:leaf-bound}
 \bc_i-\cbar=\alpha(\bc_i-\bc_j),
 \qquad 0\leq\alpha\leq\frac{n-1}{n}.
\end{equation}
\end{lemma}
\begin{proof}
The balance at the leaf in Proposition~\ref{prop:first-order} gives the
parallelism with \(\alpha=\lambda_{ij}\geq0\).
Put \(a=\bc_i-\bc_j\), choose \(b\perp a\) with
\(\|b\|=\|a\|=2\), and move only the leaf by
\[
 \bc_i(t)=\bc_j+a\cos t+b\sin t.
\]
This great circle motion preserves its sole contact. Its other separations
are strict at zero and remain so for small \(|t|\). The velocity has only
one nonzero block, equal to \(b\), and the acceleration has only one nonzero
block, equal to \(-a\). Using the globally centred objective gives
\[
 \begin{aligned}
 (M\circ\bc)''(0)
 &=\left(1-\frac1n\right)\|b\|^2-\langle\bc_i-\cbar,a\rangle\\
 &=4\left(\frac{n-1}{n}-\alpha\right).
 \end{aligned}
\]
Local minimality makes this quantity nonnegative, proving the upper bound.
The moving configuration need not remain in \(Z_n\). Recentering would
preserve both its feasibility and its second moment.
\end{proof}

The leaf condition applies to a realisation. A whole graph is excluded only
after all its possible minimum candidates have been ruled out.

\subsection{Critical directions and local minimality}

The critical admissible directions are
\begin{equation}
\label{eq:critical-cone}
 \Adm_M(\bc)=\{\bv\in\Adm(\bc):DM(\bc)[\bv]=0\}.
\end{equation}

\begin{theorem}[Critical direction criterion]
\label{thm:critical-cone}
Let \(\bc\in\Sn\) be noncollinear. Suppose that
\begin{equation}
\label{eq:admissible-first-order}
 DM(\bc)[\bv]\geq0\qquad\text{for every }\bv\in\Adm(\bc)
\end{equation}
and that
\begin{equation}
\label{eq:reduced-critical-cone}
 \Adm_M(\bc)\cap R(\bc)^\perp=\{0\}.
\end{equation}
Then \(\bc\) is an ambient strict local minimiser of \(M\) modulo
orientation preserving Euclidean motions.
\end{theorem}
\begin{proof}
Work on the slice \(\Sigma_{\bc}\) from Lemma~\ref{lem:slice-reduction}.
Suppose there are feasible points
\(\bx^{(m)}\in\Sigma_{\bc}\setminus\{\bc\}\) approaching \(\bc\) with
\(M(\bx^{(m)})\leq M(\bc)\). Write
\[
 \bx^{(m)}=\bc+t_m\bw^{(m)},\qquad
 t_m=\|\bx^{(m)}-\bc\|>0,\quad \|\bw^{(m)}\|=1.
\]
After taking a subsequence, \(\bw^{(m)}\) converges to a unit vector
\(\bw\in R(\bc)^\perp\). At every contact, feasibility and
\eqref{eq:contact-expansion} give
\[
 Dg_{ij}(\bc)[\bw^{(m)}]
 \geq-\frac{t_m}{2}\|\bw_i^{(m)}-\bw_j^{(m)}\|^2.
\]
Thus \(\bw\in\Adm(\bc)\). The moment inequality and first variation give
\(DM(\bc)[\bw]\leq0\). By \eqref{eq:admissible-first-order}, this
derivative is zero. Hence \(\bw\in\Adm_M(\bc)\cap R(\bc)^\perp\),
contrary to \eqref{eq:reduced-critical-cone}. The slice reduction gives
the conclusion.
\end{proof}

\subsection{Strict local minimality from rolling rigidity}

\begin{theorem}[Strictly positive balance and rolling rigidity]
\label{thm:positive-balance}
A noncollinear, rolling rigid configuration satisfying the centroidal
contact balance with \(\lambda_{ij}>0\) at every contact is an ambient
strict local minimiser modulo rigid motions.
\end{theorem}
\begin{proof}
For \(\bv\in\Adm(\bc)\), the balance equation gives
\[
 DM(\bc)[\bv]
 =\sum_{ij\in E(\bc)}\lambda_{ij}Dg_{ij}(\bc)[\bv]\geq0.
\]
Since every multiplier is positive, equality holds precisely when all
contact derivatives vanish. Thus \(\Adm_M(\bc)=\Roll(\bc)=R(\bc)\).
Hence \(\Adm_M(\bc)\cap R(\bc)^\perp=\{0\}\), and
Theorem~\ref{thm:critical-cone} applies.
\end{proof}

\subsection{Spatial rigidity under attachment}

The preceding criterion uses rigidity in the full spatial velocity space.
Planar rigidity alone does not supply it: after placing the centres in
the plane \(z=0\), every velocity of the form \(\bv_i=(0,0,z_i)\)
preserves contacts to first order.
For \(n>3\), some such velocities are not rigid motions.

\begin{lemma}
\label{lem:spatial-rigidity}
A noncollinear triangle with three realised contacts is rolling rigid in
\(\R^3\). If a noncollinear rolling rigid configuration is enlarged by a
centre having three contacts whose direction vectors span \(\R^3\), the
enlarged configuration is also rolling rigid.
\end{lemma}
\begin{proof}
For the triangle, the three contact differentials are independent. A linear
relation between them, examined at one vertex with two independent contact
vectors, forces the two incident coefficients to vanish, and then the
third vanishes. Their kernel in the velocity space of dimension nine has
dimension six and contains the rigid motion space of dimension six.

For the attachment statement, restrict any rolling velocity to the old
configuration and subtract its rigid motion from the whole configuration.
All old velocities then vanish. The new velocity is perpendicular to each
of three spanning contact vectors, so it vanishes as well.
\end{proof}

Two independent contact vectors would leave an orthogonal
complement of dimension one in \(\R^3\). Thus the planar attachment argument
with two contacts
does not give a general spatial rigidity rule.

\subsection{A Gram criterion in affine rank three}
\label{subsec:gram}

For five centres, put \(d_{ij}=\|\bc_i-\bc_j\|^2\), with \(d_{ii}=0\), and
form the anchored Gram matrix
\[
 B_{ij}=\frac{d_{1,i+1}+d_{1,j+1}-d_{i+1,j+1}}2,
 \qquad 1\leq i,j\leq4.
\]
Let \(H=\det B\), a polynomial in the ten squared distances. Write
\(\partial_{ij}H\) for its partial derivative with respect to \(d_{ij}\),
and \(\epsilon_{ij}\) for the coordinate form \(d\mapsto d_{ij}\) on
\(\R^{10}\).

\begin{lemma}[Gram criterion]
\label{lem:gram-criterion}
Let \(n=5\), let \(G=(V,E)\) have nonedge set \(F\neq\emptyset\), and let
\(\bc\in(\R^3)^5\) satisfy \(F_G(\bc)=0\) and have affine rank three.
Evaluate the partial derivatives of \(H\) at the squared distances of
\(\bc\). Then \(\bc\) is a critical realisation of \(G\) if and only if the
numbers \(\partial_rH\), \(r\in F\), have a common nonzero value \(h\). In
that case the contact gradients at \(\bc\) are linearly independent, and
the multipliers in~\eqref{eq:balance} are unique and given by
\[
 \lambda_{ij}=\frac15\Bigl(1-\frac{\partial_{ij}H}{h}\Bigr),
 \qquad ij\in E.
\]
\end{lemma}
\begin{proof}
Let \(\delta\) send a configuration to its ten squared distances, and let
\(X\) be the \(3\times4\) matrix of the columns \(\bc_{i+1}-\bc_1\). Then
\(B(\delta(\bc))=X^TX\) has rank three. The linear map \(d\mapsto B(d)\) is
a bijection onto the symmetric \(4\times4\) matrices: the diagonal gives the
distances to centre one, and the entries away from the diagonal give all others.
Hence \(dB\) may be taken equal to the nonzero symmetric matrix
\(\operatorname{adj}B\), so \(dH=\operatorname{tr}(\operatorname{adj}B\,dB)\ne0\).
Since \(H\circ\delta=0\), the image of \(D\delta(\bc)\) lies in \(\ker dH\).

To compute its dimension, let \(Y\) be the \(3\times4\) matrix of the
columns \(\bv_{i+1}-\bv_1\). Then \(D\delta(\bc)[\bv]=0\) is equivalent
to \(X^TY+Y^TX=0\). Since \(X\) is surjective, \(X^T\) is injective;
applying this identity to \(z\in\ker X\) gives \(Yz=0\). Hence \(Y=AX\)
for a linear map \(A\) on \(\R^3\), and surjectivity of \(X\) gives
\(A+A^T=0\). Conversely, every such velocity preserves the distances
to first order. Restoring translations gives \(\ker D\delta(\bc)=R(\bc)\).
Consequently \(\operatorname{im}D\delta(\bc)=\ker dH\), since both have
dimension nine.

By~\eqref{eq:pairwise-objective} and the chain rule, the balance holds
exactly when the linear form
\[
 \ell=\frac1{10}\sum_{i<j}\epsilon_{ij}
       -\frac12\sum_{ij\in E}\lambda_{ij}\epsilon_{ij}
\]
annihilates \(\ker dH\), or equivalently \(\ell=\mu\,dH\) for some \(\mu\).
The nonedge coefficients give \(1/10=\mu\partial_rH\) for every \(r\in F\),
so \(h=1/(10\mu)\ne0\). The edge coefficients give the stated multiplier
formula. Conversely, if the nonedge derivatives equal \(h\ne0\), that
formula gives \(\ell=dH/(10h)\), hence the balance.

A linear relation among contact gradients gives a form supported on \(E\)
annihilating \(\ker dH\), and hence proportional to \(dH\). Its zero
nonedge coefficients and \(h\ne0\) force the proportionality constant to
vanish. All coefficients are therefore zero, proving independence and
uniqueness.
\end{proof}

In Section~\ref{subsec:search}, \(DH\) is the gradient in the noncontact
distances. The lemma excludes \(DH=0\) at every critical realisation of
affine rank three and ensures that the intrinsic Hessian test of
Section~\ref{subsec:candidates} applies there. Moreover,
\(\lambda_{ij}\geq0\) if and only if \(\partial_{ij}H/h\leq1\).

\section{Global classification through contact graphs}
\label{sec:computation}

The bipyramid in Lemma~\ref{lem:upper-bounds} gives the upper bound
\(14/3\). We now account for every connected contact graph that could
attain or improve it. The search uses the necessary conditions from the
preceding sections. A separate geometric proposition excludes the critical
family before the remaining leafless graphs enter the search.

\subsection{Finite contact graph census}
\label{subsec:census}

Proposition~\ref{prop:connected} reduces the determination of the minimum
value to connected contact graphs. The maintained list, in \texttt{graph6} format,
contains 20 realisable connected graphs on five vertices. The planar disk census
and its outerplanarity reduction do not apply to spatial contact graphs.

\begin{proposition}
\label{prop:census}
Every connected graph on five vertices except the complete graph is the
exact contact graph of a packing of five spheres in \(\R^3\). The maintained
graph6 list contains precisely these twenty isomorphism classes.
\end{proposition}
\begin{proof}
Five mutually equidistant centres would give four displacement vectors
with a Gram matrix of rank four, so their contact graph cannot be complete
in \(\R^3\). Conversely, the bipyramid of
Lemma~\ref{lem:upper-bounds} has nine contacts and one strict noncontact.
The differentials of its nine contact squared distances are independent: the
three rows of the equatorial triangle are independent, and the three
contacts of each pole add independent rows because their contact vectors
span \(\R^3\). The submersion theorem permits small independent changes
to those nine squared distances. Relabel the strict noncontact as a
missing edge of any proper graph, keep the desired contacts at squared
distance four, and increase the other contact distances slightly.
The original noncontact remains strict. Thus every proper graph is
realised exactly.

Enumerating the \(2^{10}\) labelled graphs, retaining connected graphs,
and identifying isomorphic copies gives 21 classes. The SSMP
census check verifies that its graph6 list consists of the twenty proper
classes.
\end{proof}

For five spheres, ten graphs have a contact leaf and ten have none.
The former admit a common exclusion that does not require listing
their critical realisations. We give the argument here because it applies
to spatial configurations, including families and singular ones.

\begin{proposition}
\label{prop:leaves}
No connected contact graph of five spheres with a leaf contains an ambient
local minimiser of the second moment.
\end{proposition}
\begin{proof}
Suppose that \(i\) is a leaf with neighbour \(j\) at an ambient local
minimiser. By Lemma~\ref{lem:leaf},
\[
 \bc_i-\cbar=\alpha(\bc_i-\bc_j),
 \qquad 0\leq\alpha\leq\frac45.
\]
Since \(1-\alpha>0\), the neighbour and centroid determine the leaf:
\[
 \bc_i=\bc_j+2\frac{\cbar-\bc_j}{\|\cbar-\bc_j\|}.
\]
If two leaves have the same neighbour, this formula makes their centres
coincide, contrary to separation.

Otherwise choose a leaf and its neighbour. The three remaining vertices
induce a connected graph. Indeed, an isolated vertex in their induced
graph could only have been attached to the removed neighbour, giving
two leaves with that neighbour. A connected graph on three vertices
contains a contact path of two edges. Translate the chosen leaf to \(0\),
write its neighbour as \(2e\) with \(\|e\|=1\), and denote the centres
along that path by \(a,b,c\), with contacts \(ab\) and \(bc\).
The leaf equation gives \(\cbar=2\alpha e\). Thus
\[
 a+b+c=Te,\qquad T=10\alpha-2\in[-2,6].
\]
Put \(Q=\|Te-3b\|^2\). The contact lengths and separation of \(a,c\)
give
\[
 Q=\|(a-b)+(c-b)\|^2
  =16-\|a-c\|^2\leq12.
\]
For \(-2\leq T\leq0\), separation of \(b\) from the chosen leaf gives
\(\|b\|\geq2\), whence
\(\|Te-3b\|\geq3\|b\|-|T|\geq4\) and \(Q\geq16\).
For \(0\leq T\leq6\), let \(A=\|b\|^2\) and \(z=\langle b,e\rangle\).
Separation of \(b\) from the leaf and its neighbour gives
\(A-4\geq0\) and \(A-4z\geq0\). The identity
\[
 2Q-2(T-3)^2-54
  =(18-3T)(A-4)+3T(A-4z)
\]
then gives \(Q\geq(T-3)^2+27\geq27\). Both bounds contradict
\(Q\leq12\). The alternatives exhaust all graphs for five spheres with
a leaf, and the argument did not assume isolated critical points.
\end{proof}

\subsection{Search and coverage}
\label{subsec:search}

Table~\ref{tab:routes} partitions the twenty graph classes by their
minimum candidate verification route. The target graph belongs to the
nine classes treated by planar and spatial search.

\begin{table}[htbp]
\centering
\caption{Verification routes for connected contact graphs of five spheres.}
\label{tab:routes}
\begin{tabular}{lr}
\hline
Route & Graph classes\\
\hline
Spatial leaf exclusion, Proposition~\ref{prop:leaves} & 10\\
Planar and spatial candidate search & 9\\
Critical family, Proposition~\ref{prop:family} & 1\\
\hline
Total & 20\\
\hline
\end{tabular}
\end{table}

Here a critical realisation satisfies the full spatial contact balance
with real multipliers, without a sign restriction. Every ambient local
minimiser satisfies the stronger nonnegative balance by
Proposition~\ref{prop:first-order}.
The local slice accounts for rigid motions near a noncollinear
realisation. The planar and spatial searches below account for the
contact graph domains.

The ten leafless graphs require candidate analysis.
Their centre sets have affine rank two or three: a connected contact
configuration of rank one is a path and therefore has leaves. The two
rank classes are treated separately. At rank two, a spanning tree
parametrises all planar realisations by contact angles, up to planar
isometries. Outward interval subdivision tests contacts, strict
noncontacts, equilibrium, and the necessary multiplier signs. Excluded
and isolated boxes together must cover the initial angular domain.
An undecided box remains unresolved. A planar candidate is then embedded
in \(\R^3\) for the spatial minimum tests. Planar isolation does not
exclude motions out of the plane.

At rank three, put \(d_{ij}=\|\bc_i-\bc_j\|^2\). Contacts fix
\(d_{ij}=4\), and the noncontact distances are the unknowns. The
anchored Gram matrix is
\[
 B_{ij}=\frac{d_{1,i+1}+d_{1,j+1}-d_{i+1,j+1}}2,
 \qquad 1\leq i,j\leq4.
\]
Spatial realisability requires \(B\) positive semidefinite of rank three,
in particular \(H:=\det B=0\). On a regular part of this hypersurface,
criticality of \(M=(4|E|+\sum_{ij\notin E}d_{ij})/10\) requires its
gradient to lie in the row span of \(DH\). Augmented-matrix minors
express this condition polynomially. Each possible nonzero entry of
\(DH\) supplies a regular case. The case \(DH=0\) is retained separately
with Gram witnesses of rank three. Thus every admissible spatial critical
realisation belongs to a planned case, without a generic rank
assumption.

Exact polynomial bases distinguish empty systems, systems with a
finite complex solution set, and systems of positive algebraic
dimension. For finite systems, a verified univariate representation
accounts for every root before the real roots are reconstructed and
tested for Gram positivity, exact rank, strict noncontacts, and the
original spatial contact balance. This algebraic exhaustion takes the
place of angular box coverage in the spatial branch. Positive
algebraic dimension alone does not establish a real admissible family.
Such a case needs a separate argument for the whole domain.

A search branch is covered only when every initial planar box or planned
spatial algebraic case is excluded or accounted for by verified roots.
An operational limit or unsupported algebraic case remains unresolved. For five spheres SSMP excludes
the ten graphs with leaves by Proposition~\ref{prop:leaves} and the graph
\texttt{D\textasciigrave{}\{} by Proposition~\ref{prop:family} before planning
the search. It covers all nine planar tasks and 63 spatial algebraic cases
on the remaining nine graphs: 72 of 72 planned search cases. Including the
eleven exclusions made before search, its coverage record is 83 of 83, with
no pending tasks under this plan. The verdict for the excluded graph follows
from Proposition~\ref{prop:family}.

\subsection{The critical family}

The systems of positive dimension for \texttt{D\textasciigrave{}\{}
have a geometric description that also accounts for possible isolated
realisations outside the family. The graph consists of a vertex joined
to four others, with two disjoint contacts among those four. The next
proposition concerns all admissible critical realisations of this graph,
not merely the roots returned by its regular polynomial systems.

\begin{proposition}
\label{prop:family}
Up to spatial isometry and relabelling that preserves the graph, every admissible
critical realisation of \texttt{D\textasciigrave{}\{} has its common
vertex at \(0\) and its other centres at
\[
 U+v,\quad U-v,\quad -U+w,\quad -U-w,
 \qquad \|U\|^2=3,\quad \|v\|^2=\|w\|^2=1,
 \quad U\cdot v=U\cdot w=0.
\]
Conversely, every such realisation is admissible and critical. Its
parameter \(\theta=\arccos|v\cdot w|\in[0,\pi/2]\) describes
the family up to isometry and relabelling that preserves the graph. The class
\(\theta=0\) is planar, and the other classes have affine rank three. No member is an ambient local minimiser.
\end{proposition}
\begin{proof}
Put the common vertex at \(0\). Write the other centres as
\(U\pm v\) and \(V\pm w\), pairing the two contacts away from the
common vertex. Each outer centre lies at distance two from \(0\), and
the members of each pair lie at distance two from one another.
Consequently,
\[
 \|U\|^2=\|V\|^2=3,\quad \|v\|^2=\|w\|^2=1,
 \quad U\cdot v=V\cdot w=0.
\]
The centroid is \(2(U+V)/5\), so
\[
 M=8-\frac25\|U+V\|^2.
\]
Rotate either complete outer triangle about the common vertex, holding
the other fixed. This preserves its contacts. All noncontacts remain
strict for sufficiently small rotations. At a critical realisation,
the first derivative of \(M\) under every such rotation vanishes.
Hence \(U\times V=0\), and equal norms give \(V=U\) or \(V=-U\).

If \(V=U\), each distance between centres from different pairs is of the form
\(\|v\pm w\|\leq2\), contrary to the required strict noncontacts.
Thus \(V=-U\). Now \(U\) is perpendicular to both \(v\) and \(w\),
and every squared distance between centres from different pairs is
\(12+\|\pm v\pm w\|^2\geq12\). The four centres sum to zero.
Assigning multiplier one to each contact with the common vertex and
zero to the two contacts within the pairs gives the original contact
balance. This proves admissibility, criticality, and completeness,
including the planar class. The lines spanned by \(v\) and \(w\) lie in
\(U^\perp\). Swaps within each pair reverse the corresponding unit
vector, and orthogonal maps of \(U^\perp\) identify any two pairs of
lines with the same acute angle. Exchanging the triangles also
preserves that angle.

Finally, fix one triangle and rotate the other so that its midpoint
\(U(t)\) makes angle \(t\) with \(U\). The contacts remain fixed and
the strict noncontacts remain open near zero. Along this feasible curve,
\[
 M(t)=8-\frac{12}{5}(1-\cos t),\qquad
 (M\circ\bc)''(0)=-\frac{12}{5}<0.
\]
The same construction applies in the planar class, with the
rotation allowed to leave their plane. No member is a local minimiser.
\end{proof}


\begin{figure}[htbp]
\centering
\begin{tikzpicture}[x=0.93cm,y=0.93cm,
  contact/.style={
    black!68,opacity=0.82,
    line width=0.72pt,line cap=round},
  centrelabel/.style={
    font=\footnotesize,text=black!78,inner sep=0.3pt},
  paneltitle/.style={
    font=\small,align=center,text=black!85,inner sep=1pt},
  rotation/.style={
    sphereink!80,line width=0.8pt,->,line cap=round}]

\begin{scope}[shift={(0,0)}]

\coordinate (s1) at (0.00000,0.00000);
\coordinate (s2) at (1.00000,1.73205);
\coordinate (s3) at (-1.00000,1.73205);
\coordinate (s4) at (1.00000,-1.73205);
\coordinate (s5) at (-1.00000,-1.73205);

\foreach \i/\col in {
  4/spherecoral,
  5/spherecoral,
  2/sphereblue,
  3/sphereblue,
  1/black!20}{
  \shade[ball color=\col,opacity=0.45]
    (s\i) circle[radius=1];
  \draw[sphereink!65,opacity=0.64,line width=0.5pt]
    (s\i) circle[radius=1];
}

\foreach \i/\j in {1/2,1/3,1/4,1/5,2/3,4/5}{
  \draw[contact] (s\i)--(s\j);
}

\foreach \i/\dx/\dy in {
  1/0.22/0,
  2/0.24/0.1,
  3/-0.24/0.1,
  4/0.24/-0.1,
  5/-0.24/-0.1}{
  \fill[black!68] (s\i) circle[radius=0.035];
  \node[centrelabel] at ($(s\i)+(\dx,\dy)$) {\i};
}

\node[paneltitle,anchor=north] at (0,-3.05)
  {\textbf{(a)} Planar\\$\theta=0$, $M=8$};

\end{scope}

\begin{scope}[shift={(5.0,0)}]

\coordinate (s1) at (0.00000,0.00000);
\coordinate (s2) at (0.78801,1.33190);
\coordinate (s3) at (-0.78801,1.83272);
\coordinate (s4) at (0.61566,-1.26179);
\coordinate (s5) at (-0.61566,-1.90282);

\foreach \i/\col in {
  2/sphereblue,
  3/sphereblue,
  5/spherecoral,
  1/black!20,
  4/spherecoral}{
  \shade[ball color=\col,opacity=0.45]
    (s\i) circle[radius=1];
  \draw[sphereink!65,opacity=0.64,line width=0.5pt]
    (s\i) circle[radius=1];
}

\foreach \i/\j in {1/2,1/3,1/4,1/5,2/3,4/5}{
  \draw[contact] (s\i)--(s\j);
}

\foreach \i/\dx/\dy in {
  1/0.23/0,
  2/0.23/0.1,
  3/-0.23/0.1,
  4/0.24/-0.05,
  5/-0.24/-0.08}{
  \fill[black!68] (s\i) circle[radius=0.035];
  \node[centrelabel] at ($(s\i)+(\dx,\dy)$) {\i};
}

\node[paneltitle,anchor=north] at (0,-3.05)
  {\textbf{(b)} Spatial\\$\theta=\pi/2$, $M=8$};

\end{scope}

\begin{scope}[shift={(10.0,0)}]

\coordinate (s1) at (0.00000,0.00000);
\coordinate (s2) at (1.93185,0.51764);
\coordinate (s3) at (0.51764,1.93185);
\coordinate (s4) at (1.00000,-1.73205);
\coordinate (s5) at (-1.00000,-1.73205);

\foreach \i/\col in {
  4/spherecoral,
  5/spherecoral,
  2/sphereblue,
  3/sphereblue,
  1/black!20}{
  \shade[ball color=\col,opacity=0.45]
    (s\i) circle[radius=1];
  \draw[sphereink!65,opacity=0.64,line width=0.5pt]
    (s\i) circle[radius=1];
}

\foreach \i/\j in {1/2,1/3,1/4,1/5,2/3,4/5}{
  \draw[contact] (s\i)--(s\j);
}

\draw[sphereink!65,dashed,line width=0.65pt]
  (s1)--(0,{sqrt(3)});

\draw[sphereink!65,densely dotted,line width=0.65pt]
  (s1)--($(s2)!0.5!(s3)$);

\draw[rotation]
  (0,1.35) arc[start angle=90,end angle=45,radius=1.35];

\node[
  font=\footnotesize,
  text=sphereink!90,
  inner sep=1pt,
  fill=white,
  fill opacity=0.8,
  text opacity=1
] at (0.52,1.57) {$t$};

\foreach \i/\dx/\dy in {
  1/-0.24/0,
  2/0.23/0.1,
  3/-0.25/0.14,
  4/0.24/-0.1,
  5/-0.24/-0.1}{
  \fill[black!68] (s\i) circle[radius=0.035];
  \node[centrelabel] at ($(s\i)+(\dx,\dy)$) {\i};
}

\node[paneltitle,anchor=north] at (0,-3.05)
  {\textbf{(c)} Decreasing variation\\$t=\pi/4$, $M(t)<8$};

\end{scope}
\end{tikzpicture}
\caption{The critical family and its exclusion from local
minimality. (a) The planar realisation with $\theta=0$.
(b) The spatial realisation with $\theta=\pi/2$.
Both have second moment $M=8$.
(c) A contact preserving rotation through $t=\pi/4$
that decreases the second moment.
Grey segments represent realised contacts.
All centres are projected orthographically.}
\label{fig:critical-family}
\end{figure}
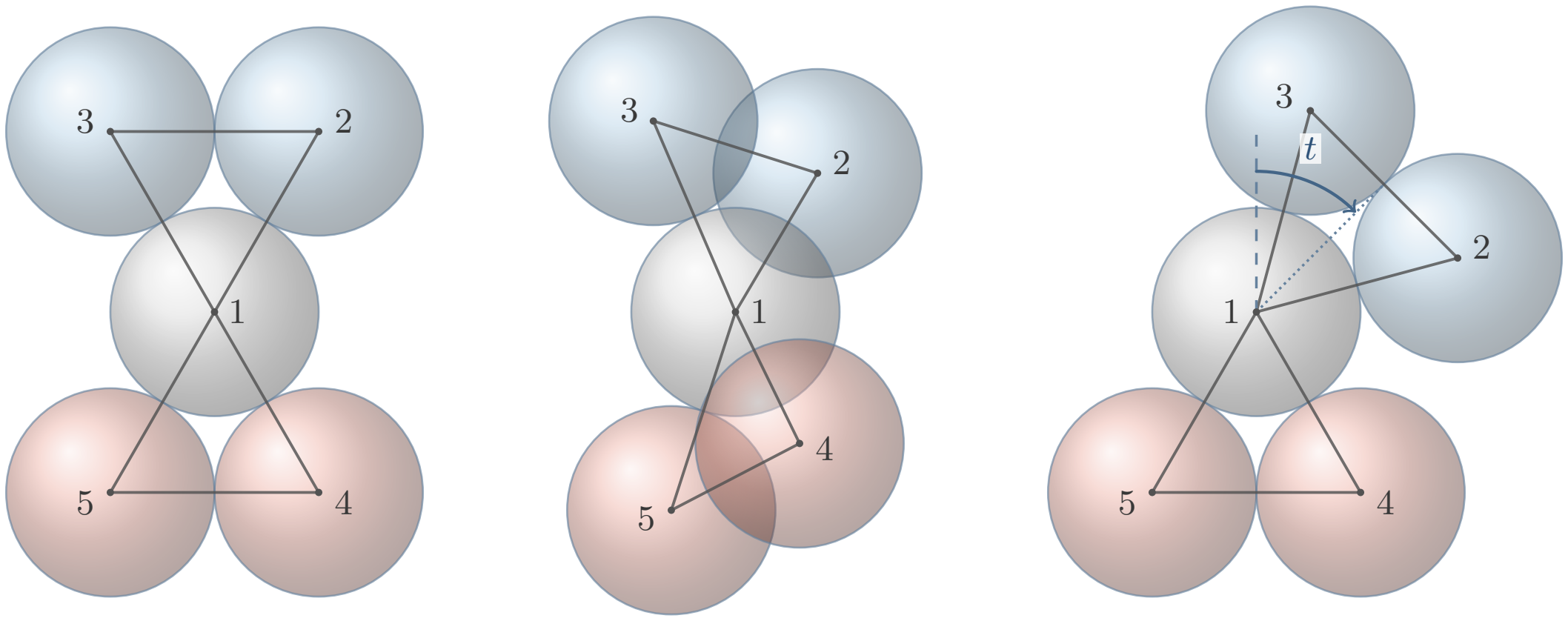

The proposition closes the real admissible critical geometry of this
graph without decomposing the polynomial systems of positive dimension
over the complex numbers. SSMP checks its universal vertex and the two
disjoint contacts among the outer vertices before applying the
proposition. SSMP records the graph's analytic exclusion
before the other nine leafless graphs enter the search.

\subsection{Candidate analysis}
\label{subsec:candidates}

The search tests full contact balance, exact contact and strict
noncontact conditions on each retained root. For a candidate with
nonnegative physical multipliers and independent active contact
gradients, it restricts the intrinsic Hessian of
Proposition~\ref{prop:intrinsic-formula} to the rolling space modulo rigid
motions. A verified negative direction excludes ambient local minimality by
Lemma~\ref{lem:second-order}. The remaining candidates are compared with \(14/3\) using
exact algebraic values or outward interval endpoints. Numerical
approximations do not establish exclusions.

The SSMP report gives the outcomes for each graph in
Table~\ref{tab:verdicts}. The five decisions based on negative second variation include
two isolated planar boxes for \texttt{Djs}. The graph
\texttt{D\textasciigrave{}\{} is excluded analytically before the search.
Every graph outside the target is thereby excluded from the global minimum.
The five second order decisions occur individually as follows: one each for \texttt{Dhc}, \texttt{Dlc}, and \texttt{Dl\{}, and two for \texttt{Djs}. The planar decisions use
outward interval bounds. The spatial decision for \texttt{Dl\{} uses
exact algebraic data. No second order decision is inferred from a
floating point approximation.

\begin{table}[htbp]
\centering\small
\caption{Minimum candidate outcomes for the ten leafless graphs. The
critical family is excluded before the search on the other nine graphs.}
\label{tab:verdicts}
\begin{tabular}{@{}ll@{}}
\hline
Graph6 & Minimum candidate outcome\\
\hline
\texttt{D]o}, \texttt{D]w} & No retained candidate\\
\texttt{DF\{}, \texttt{Df\{} & First order exclusion\\
\texttt{Dhc}, \texttt{Dlc}, \texttt{Djs}, \texttt{Dl\{} & Negative second variation\\
\texttt{D\textasciigrave{}\{} & Critical family excluded by Proposition~\ref{prop:family}\\
\texttt{Dn\{} & Triangular bipyramid\\
\hline
\end{tabular}
\end{table}

\paragraph{Computational trust boundary.}
The planar branch relies on outward interval enclosures, including the
trigonometric and linear algebra operations supplied by its ArbNumerics
environment~\cite{arb} and the Krawczyk test~\cite{krawczyk}. The spatial
branch relies on exact rational and real algebraic operations, including
the polynomial basis and univariate representation routines in its pinned
Julia environment~\cite{nemo,groebner,rur}. Floating point
calculations may select a pivot, preconditioner or trial direction, but a
discard requires a subsequent exact identity or strict interval bound.
The computation does not produce an independent certificate for every discarded planar box; the validity of the computational exclusions therefore rests on the implementation~\cite{ssmp}, its underlying libraries, and the mathematical validity of the tests described above.

\subsection{The target and global classification}
\label{subsec:classification}

Label the equatorial triangle by \(1,2,3\) and the two poles by
\(4,5\). The contact set is
\(\{12,13,23,14,24,34,15,25,35\}\). The pole pair \(45\) is the
sole noncontact. Figure~\ref{fig:bipyramid-contact} shows the realised
five unit spheres and their contact graph.

\begin{proposition}
\label{prop:target}
The graph \texttt{Dn\{} has exactly one admissible realisation up to
isometry and relabelling. It is an ambient strict local minimiser modulo
isometries, and its second moment is \(14/3\).
\end{proposition}
\begin{proof}
This graph is the complete graph on five vertices with one edge removed.
Its three vertices of degree four form an equilateral triangle of side
two. Each remaining centre has distance two from all three triangle
vertices, so it lies at one of the two intersections of three spheres.
The centres must occupy opposite intersections, since otherwise they
would coincide. This gives the bipyramid in
Lemma~\ref{lem:upper-bounds}, with its missing distance between the poles
strictly greater than two and \(M=14/3\).

The centroid is zero. Set
\[
 \lambda_{12}=\lambda_{13}=\lambda_{23}=\frac19,
 \qquad
 \lambda_{i4}=\lambda_{i5}=\frac13\quad(i=1,2,3).
\]
At either pole, the three contact vectors sum to three times its
position, so these multipliers give its centroidal balance equation.
At an equatorial centre \(\bc_i\), the two pole contributions sum to
\(\tfrac23\bc_i\), while the two equatorial contact contributions sum
to \(\tfrac13\bc_i\). Thus all five equations~\eqref{eq:balance}
hold with strictly positive multipliers.
The equatorial triangle is rolling rigid by
Lemma~\ref{lem:spatial-rigidity}. Each pole has three contact
direction vectors spanning \(\R^3\), so two applications of the
same lemma make the full bipyramid rolling rigid. The contact Jacobian
therefore has rank \(15-6=9\), equal to the number of contacts.
Its strict ambient
local minimality follows from Theorem~\ref{thm:positive-balance}.
\end{proof}

\begin{theorem}[Minimum for five spheres]
\label{thm:five-sphere-global}
For every packing of five unit spheres in \(\R^3\),
\[
 M(\bc)\geq\frac{14}{3},
\]
with equality exactly for the triangular bipyramid, up to isometry
and relabelling.
\end{theorem}
\begin{proof}

The graph exclusions reported in Table~\ref{tab:verdicts} use the
SSMP run described in Section~\ref{subsec:search}.
Existence and Proposition~\ref{prop:connected} show that every global
minimiser is connected. Proposition~\ref{prop:census} places its contact graph in
the census of twenty classes. Proposition~\ref{prop:leaves} excludes the ten
graphs with leaves. The planar and spatial search covers nine of the
remaining graphs, and Table~\ref{tab:verdicts} records their candidate
exclusions. Proposition~\ref{prop:family} excludes every admissible
critical realisation of the remaining graph from ambient local
minimality. Hence a
connected global minimiser has graph \texttt{Dn\{} and, by
Proposition~\ref{prop:target}, moment \(14/3\) and the asserted form.
\end{proof}

\section*{Acknowledgements}

The mathematical arguments and the conceptual architecture of the paper were
developed by the authors. AI assistance (GPT-6.3 Astra) was used in the
preparation of Figures~\ref{fig:bipyramid-contact}
and~\ref{fig:critical-family}, the checking of mathematical arguments, and the
proofreading of the manuscript. Specifically, the proofs of
Theorem~\ref{thm:finite-reduction} and Lemma~\ref{lem:gram-criterion} were
checked and refined with the assistance of this model. The SSMP verification
code used for the computational exclusions in
Theorem~\ref{thm:five-sphere-global} and the census check in
Proposition~\ref{prop:census} was developed with the assistance of GPT-6.3
Astra and Claude Opus 5.6. The authors take full responsibility for the
contents and results of this paper.

\end{document}